\documentclass[11pt,a4paper]{article}
\usepackage[hmargin=24mm,vmargin=27mm]{geometry}
\usepackage[utf8]{inputenc}
\usepackage[T1]{fontenc}
\usepackage{lmodern}
\usepackage{mathtools,amssymb,amsthm}
\usepackage{microtype}
\usepackage{enumitem}
\usepackage{needspace}
\usepackage[numbers,square]{natbib}
\usepackage{xcolor}
\usepackage[colorlinks=true,hyperfootnotes=false,bookmarksnumbered=true]{hyperref}

\definecolor{crossref}{HTML}{194BA4}
\definecolor{citation}{HTML}{AF3224}
\hypersetup{
  linkcolor=crossref,
  citecolor=citation,
  urlcolor=crossref,
  pdftitle={Forward and time-reversed path laws for the two-dimensional stochastic Navier--Stokes equations},
  pdfauthor={Siyu Liang},
  pdfsubject={Time reversal, mutual singularity, and the common part of path laws},
  pdfkeywords={stochastic Navier--Stokes equations, Fourier modes, time reversal, invariant measures, mutual singularity}
}

\setlist[enumerate]{label=\textup{(\roman*)},leftmargin=2em,itemsep=5pt,topsep=6pt}
\numberwithin{equation}{section}
\newtheorem{theorem}{Theorem}[section]
\newtheorem{proposition}[theorem]{Proposition}
\newtheorem{lemma}[theorem]{Lemma}
\newtheorem{corollary}[theorem]{Corollary}
\theoremstyle{definition}
\newtheorem{definition}[theorem]{Definition}
\newtheorem{remark}[theorem]{Remark}
\newtheorem*{remark*}{Remark}
\newtheorem{example}[theorem]{Example}
\newcommand{\R}{\mathbb R}
\newcommand{\Z}{\mathbb Z}
\newcommand{\T}{\mathbb T}
\newcommand{\Zset}{\mathcal{Z}_0}
\newcommand{\Zsettitle}{\texorpdfstring{$\Zset$}{Z\unichar{8320}}}
\newcommand{\BiotSavart}{\mathcal{K}}
\newcommand{\tH}{\widetilde H}
\newcommand{\E}{\mathbb E}
\newcommand{\Prob}{\mathbb P}
\newcommand{\X}{\mathcal X}
\newcommand{\Jset}{\mathcal J}
\newcommand{\Rev}{\mathcal R}
\newcommand{\PathP}{\mathsf P}
\newcommand{\PathQ}{\mathsf Q}
\newcommand{\OU}{\mathsf G}

\newcommand{\ellnoise}{\ell^2(\Zset)}
\newcommand{\ip}[2]{(#1,#2)}
\newcommand{\norm}[1]{\|#1\|}
\newcommand{\dd}{\mathrm{d}}
\DeclareMathOperator{\spanop}{span}
\newcommand{\Law}{\mathcal{L}}
\DeclareMathOperator{\diver}{div}
\DeclareMathOperator{\curl}{curl}
\allowdisplaybreaks[1]
\title{\LARGE\bfseries Forward and time-reversed path laws for the\\
  two-dimensional stochastic Navier--Stokes equations}
\author{Siyu Liang\thanks{Corresponding author. Email:
  \href{mailto:liangsiyu1994@163.com}{\nolinkurl{liangsiyu1994@163.com}}.
  ORCID: \href{https://orcid.org/0009-0000-7506-7240}{0009-0000-7506-7240}.}\\[0.4em]
  \small\itshape School of Mathematics and Statistics, Nanjing University of Science and Technology\\
  \small\itshape Nanjing 210094, China}
\date{}

\begin{document}
\maketitle

\begin{abstract}
We study time reversal $u(t)\mapsto u(T-t)$ for the two-dimensional
stochastic Navier--Stokes equations on $\T^2$. The additive
Hilbert--Schmidt noise acts independently on Fourier modes indexed
by a symmetric set of wave vectors.
We prove that the forward and reversed path laws are mutually
singular whenever two forced wave vectors are nonparallel and
have different lengths. This holds for every initial distribution
on the velocity space and every $T>0$, even when all Fourier modes
are forced. If the forced wave vectors are all collinear or all have the same
length, the dynamics on the closed linear span of the forced modes
reduce to an Ornstein--Uhlenbeck process. For any initial distribution,
we give an explicit formula for the density of the common part
of the two path laws with respect to the stationary
Ornstein--Uhlenbeck path law. This density depends on the path
only through its endpoints. In this case, the invariant Gaussian measure
of the Ornstein--Uhlenbeck process is the unique reversible invariant
probability measure of the full system.


\end{abstract}

\section{Introduction}\label{sec:introduction}
For a statistically stationary flow, a single snapshot of the
velocity field carries no information about the direction of time.
Nevertheless, mutual singularity of the forward and reversed path
laws on every time interval of positive length allows one to
determine the direction of time almost surely from an arbitrarily
short continuous observation of the velocity field.
We study this problem for the incompressible Navier--Stokes system on
$\T^2\coloneqq[-\pi,\pi]^2$ with additive noise in the form
\begin{equation}\label{eq:ns-pressure}
 \left\{
 \begin{aligned}
  \dd u+\bigl[(u\cdot\nabla)u-\Delta u\bigr]\dd t
       &=-\nabla p\,\dd t+\sigma\,\dd W(t),\\
  \diver u&=0,\\
  u(0)&=u_0,
 \end{aligned}
 \right.
\end{equation}
where $u$ is the velocity field, $p$ is the pressure,
$W$ is a cylindrical Wiener process  and 
$\sigma$ is  a Hilbert--Schmidt operator into $H$, where 
 $H$ is the space of divergence-free vector fields in
$L^2(\T^2;\R^2)$ with zero spatial mean.

For any $H$-valued random variable $u_0$ independent of the
driving noise, system~\eqref{eq:ns-pressure} admits a pathwise unique global solution $u$ with continuous trajectories in $H$.
Moreover, the law of $u$ is uniquely determined by its initial distribution $\mu=\Law(u_0)$
(see~\cite[Theorem~2.4.6 and Proposition~2.4.7]{KS}).
Throughout this paper, 
for every $T>0$, we denote by $\PathP_T^\mu$ and $\PathQ_T^\mu$
the laws of $(u(t))_{0\le t\le T}$ and $(u(T-t))_{0\le t\le T}$, respectively, on $C([0,T];H)$. 
For two probability measures $P$ and $Q$, we write $P\wedge Q$ for
their common part, the largest measure dominated by both. Its mass
is the maximal probability of agreement in a coupling of $P$ and
$Q$ (see, for example,~\cite{Vaserstein1969}). In particular, $P\perp Q$ if and only if
$P\wedge Q=0$.

Let $\Zset$ be the nonempty symmetric set of forced wave vectors and $S$ the closed
linear span of the forced modes in $H$. We allow finitely or infinitely many forced
modes, including full Fourier forcing, with arbitrary positive amplitudes satisfying
the Hilbert--Schmidt condition. The set $\Jset(\Zset)$ consists of all sums $k+\ell$
with $k,\ell\in\Zset$ nonparallel and of different lengths.

For finite $\Zset$, Hairer and Mattingly~\cite[Theorem~2.3 and Proposition~4.4]{HM}
showed that if the forced wave vectors are collinear or all have the same length,
the vorticity dynamics on the span of the forced modes reduce to an
Ornstein--Uhlenbeck process. This observation inspired our approach to
Theorem~\ref{thm:main}(i).

In our notation, the geometric condition above reads $\Jset(\Zset)=\varnothing$.
The same reduction then holds for the velocity on $S$ even when $\Zset$ is
infinite (see Lemmas~\ref{lem:geometry} and~\ref{lem:ou-restriction}).
We denote its invariant Gaussian measure by $\gamma$ and its stationary path law
on $[0,T]$ by $\OU_T$. For an arbitrary initial distribution on $H$, the question
is whether paths outside $S$ can contribute to $\PathP_T^\mu\wedge\PathQ_T^\mu$.

\medskip
\textbf{Main result (Theorem~\ref{thm:main}):}
We determine $\PathP_T^\mu\wedge\PathQ_T^\mu$ for every initial distribution
$\mu$ on $H$ and every $T>0$. If $\Jset(\Zset)=\varnothing$, only paths in
$C([0,T];S)$ contribute, and we give an explicit formula for the density
with respect to $\OU_T$ in terms of the two endpoints. If $\Jset(\Zset)\ne\varnothing$,
the two path laws are mutually singular.
When $\mu$ is invariant, we obtain
\[
 \PathP_T^\mu\wedge\PathQ_T^\mu=
 \begin{cases}
  \mu(S)\OU_T, & \Jset(\Zset)=\varnothing,\\
  0, & \Jset(\Zset)\ne\varnothing.
 \end{cases}
\]
In general, two path laws may become mutually singular as the
observation interval grows (see, for instance,~\cite{CU}).
Here, however, for every invariant initial distribution, the mass
of the common part is independent of $T>0$.

For forcing on a single Fourier shell of radius $R>1$, Liu, Liu and
Shi~\cite[Theorems~A(ii) and~2.1]{LLS2026} showed that, at sufficiently
small viscosity, the invariant Gaussian measure on $S$ coexists with
an ergodic invariant measure assigning zero mass to $S$.
It follows from the formula above that the same equation admits both
a reversible stationary solution and a stationary solution whose forward
and reversed path laws are mutually singular for every $T>0$
(see Section~\ref{sec:examples}).

\medskip
\textbf{Idea of the proof:}
Time reversal changes the sign of the drift in the equations for the unforced
modes. Hence every unforced coordinate must be constant on a path satisfying
both sets of equations. In part~(i), we use quadratic variation and the energy
cancellation to show that these constants vanish almost surely under
$\PathP_T^\mu\wedge\PathQ_T^\mu$. On $S$, only the part of $\mu|_S$ absolutely continuous with respect to
$\gamma$ contributes. By reversibility of the stationary Ornstein--Uhlenbeck
process, its density enters the forward law at the initial point and the
reversed law at the terminal point.

In part~(ii), if two forced modes generate an unforced mode, a second
quadratic variation argument shows that the probability of this coordinate
remaining constant is zero. 

The main difficulty arises when all modes generated
by nonzero interactions are themselves forced, as in the case of full Fourier forcing.
Assuming that $\PathP_T^\mu\wedge\PathQ_T^\mu\ne0$, we construct a time-reversal
invariant probability measure with finite relative entropy with respect to the
forward law. This yields an integration by parts formula with a square-integrable
correction to the normalized drift. By choosing pairs of high frequencies with
a fixed difference, we show that the corresponding fixed Fourier coordinate must
vanish almost surely under the time-averaged law. Since this coordinate is
directly forced, this contradicts the integration by parts formula.

\medskip
\textbf{Related work:} Gubinelli and Jara~\cite[Sections~2 and~7]{GJ2013} used forward and
backward martingales to estimate the nonlinearity in a hyperviscous
Navier--Stokes model.
Baiesi and Maes~\cite{BM} studied entropy production in a finite
Fourier model by reversing both time and the sign of the vorticity.
Jak\v si\'c et al.~\cite{JNPS} conjectured
that the forward and backward stationary laws of a fluid--particle
system sampled at integer times are inequivalent. Here we observe
the velocity field alone, continuously on $[0,T]$, and preserve its
sign under time reversal.

For finite-dimensional stationary diffusions,
Da Costa and Pavliotis~\cite[Theorems~4.1 and~4.4]{DCP} related
equivalence and mutual singularity of the path laws to a range
condition on the irreversible drift.
For a stationary process, entropy production is often expressed
in terms of the relative entropy between its forward and reversed
path laws.
For diffusions, entropy bounds can be used to identify the reversed
drift~\cite{FW,CCGL}. In infinite dimensions,
Gaussian reference measures yield entropy production formulas
for classes of stochastic evolution equations~\cite{DZZ,LG2026}.
Li, Zhao and Zhu~\cite[Theorem~3.4]{LZZEPR} obtained a lower
bound on the entropy production rate in terms of the mean
Cameron--Martin energy of the irreversible drift.

However, infinite relative entropy alone does not imply
mutual singularity of the two path laws. Indeed, the reversed
law may have a nonzero singular component with respect to the
forward law while their common part is nonzero. For the role
of this singular component in absolute irreversibility,
see~\cite{MFU}. We therefore consider the relative entropy of a normalized
restriction of the common part with respect to the forward law.

Section~\ref{sec:preliminaries} contains the preliminaries.
We state and prove the main theorem in Sections~\ref{sec:main} and~\ref{sec:proof},
respectively. Section~\ref{sec:examples} gives examples and discusses the
time reversal $u(t)\mapsto-u(T-t)$ used in physics.

\needspace{12\baselineskip}
\section{Preliminaries}\label{sec:preliminaries}

\subsection{Function spaces and operators}

For $u,v\in L^2(\T^2;\R^2)$, we write
\[
 \ip{u}{v}\coloneqq\int_{\T^2}u\cdot v\,\dd x,
 \qquad \norm{u}_{L^2}^2\coloneqq\ip{u}{u}.
\]
The Sobolev space $H^1(\T^2;\R^2)$ consists of all $u\in L^2(\T^2;\R^2)$
whose first-order weak derivatives belong to $L^2(\T^2;\R^2)$.
We equip it with the norm
\[
 \norm{u}_{H^1}\coloneqq
 \bigl(\norm{u}_{L^2}^2+\norm{\nabla u}_{L^2}^2\bigr)^{1/2}
\]
and denote its dual by $H^{-1}(\T^2;\R^2)$.

For $u=(u_1,u_2)$, we write
\[
 \diver u\coloneqq\partial_1u_1+\partial_2u_2
\]
and set
\[
 H\coloneqq\left\{u\in L^2(\T^2;\R^2):\diver u=0,
                   \ \int_{\T^2}u\,\dd x=0\right\},
 \qquad \tH^1\coloneqq H^1(\T^2;\R^2)\cap H.
\]
Let $\tH^{-1}$ be the dual of $\tH^1$.
Identifying $h\in H$ with $v\mapsto\ip{h}{v}$ gives
$\tH^1\subset H\subset\tH^{-1}$.

Let $\mathcal P:L^2(\T^2;\R^2)\to H$ be the orthogonal projection
onto $H$ (the Leray projection).
Its Fourier representation shows that $\mathcal P$ is bounded from
$H^1(\T^2;\R^2)$ to $\tH^1$ and extends by duality to a bounded map from
$H^{-1}(\T^2;\R^2)$ to $\tH^{-1}$.

For smooth $v,z\in H$, set
\begin{equation}\label{eq:B-definition}
 B(v,z)\coloneqq\mathcal P((v\cdot\nabla)z),\qquad
 C(v,z)\coloneqq B(v,z)+B(z,v).
\end{equation}
For $v,z,\varphi\in\tH^1$, the extension of $B$ is given by
\[
 \langle B(v,z),\varphi\rangle_{\tH^{-1},\tH^1}
 \coloneqq-\int_{\T^2}(v\cdot\nabla\varphi)\cdot z\,\dd x.
\]
The embedding $H^1\hookrightarrow L^4$ shows that
$B,C:\tH^1\times\tH^1\to\tH^{-1}$ are continuous.
For $u\in\tH^1$, integration by parts and Ladyzhenskaya's inequality
\[
 \norm{u}_{L^4}^2\le C_0\norm{u}_{L^2}\norm{u}_{H^1}
\]
give
\begin{equation}\label{eq:energy-cancellation}
 \langle B(u,u),u\rangle=0,
 \qquad
 \norm{B(u,u)}_{\tH^{-1}}
       \le C_0\norm{u}_{L^2}\norm{u}_{H^1}.
\end{equation}

Throughout the paper, we omit $\T^2$ from the notation for function
spaces whenever no confusion can arise.

\subsection{Fourier forcing and the Navier--Stokes equation}\label{sec:fourier-forcing}

For the noise in~\eqref{eq:ns-pressure}, we use the scalar Fourier
functions of Hairer and Mattingly~\cite[Section~2]{HM}. For
$k=(k_1,k_2)\in\Z^2\setminus\{0\}$, set
\begin{equation}\label{eq:fourier-basis}
 f_k(x)\coloneqq
 \begin{cases}
  \sin(k\cdot x),& k_2>0\ \text{or}\ (k_2=0,\ k_1>0),\\
  \cos(k\cdot x),& \text{otherwise}.
 \end{cases}
\end{equation}
For $k=(k_1,k_2)$, a scalar function $f$ and a vector field
$u=(u_1,u_2)$, we write
\[
 k^\perp\coloneqq(-k_2,k_1),\qquad
 \nabla^\perp f\coloneqq(-\partial_2f,\partial_1f),\qquad
 \curl u\coloneqq\partial_1u_2-\partial_2u_1.
\]
For a scalar $f\in H^{-1}(\T^2)$ with zero spatial mean, set
\begin{equation}\label{eq:biot-savart}
 \BiotSavart f\coloneqq\nabla^\perp\Delta^{-1}f,
 \qquad h_k\coloneqq \BiotSavart f_k.
\end{equation}
For $u\in H$, the vorticity $w\coloneqq\curl u$ satisfies
$\BiotSavart w=u$ by Fourier expansion.
The fields $h_k$ form an orthogonal basis of $H$ with
\[
 \curl h_k=f_k,\qquad \Delta h_k=-|k|^2h_k.
\]
We normalize them by setting
\begin{equation}\label{eq:normalized-basis}
 e_k\coloneqq\frac{h_k}{\norm{h_k}_{L^2}},
 \qquad \norm{h_k}_{L^2}^2=\frac{2\pi^2}{|k|^2},
 \qquad k\in\Z^2\setminus\{0\}.
\end{equation}
Thus $\{e_k:k\ne0\}$ is an orthonormal basis of $H$, with
\[
 \curl e_k=\frac{f_k}{\norm{h_k}_{L^2}},\qquad
 -\Delta e_k=|k|^2e_k.
\]
For $u\in H$ and $k\in\Z^2\setminus\{0\}$, we write $u_k\coloneqq\ip{u}{e_k}$
for the $k$th Fourier coordinate of $u$.
For $N\ge1$, let $J_N$ denote the orthogonal projection
in $H$ onto $\spanop\{e_k:0<|k|\le N\}$.

Fix a nonempty set of forced wave vectors and positive noise amplitudes
satisfying
\begin{equation}\label{eq:forcing-assumptions}
 \Zset\subseteq\Z^2\setminus\{0\},\qquad \Zset=-\Zset,
 \qquad \sigma_k>0\quad(k\in\Zset).
\end{equation}
We write
\[
 \Zset^c\coloneqq\Z^2\setminus(\Zset\cup\{0\})
\]
for the set of unforced wave vectors.
On a filtered probability space $(\Omega,\mathcal F,(\mathcal F_t)_{t\ge0},\Prob)$
satisfying the usual conditions, let $(W^k)_{k\in\Zset}$ be independent
standard real Brownian motions with respect to $(\mathcal F_t)_{t\ge0}$.
Write
\begin{equation}\label{eq:noise}
 \sigma\,\dd W(t)\coloneqq\sum_{k\in\Zset}\sigma_ke_k\,\dd W^k(t),\qquad
 E_0\coloneqq\sum_{k\in\Zset}\sigma_k^2<\infty.
\end{equation}
The noise operator acts on $a=(a_k)_{k\in\Zset}\in\ellnoise$ by
\[
 \sigma a\coloneqq\sum_{k\in\Zset}a_k\sigma_ke_k.
\]
Its squared
Hilbert--Schmidt norm is $E_0$.
The series $\sum_{k\in\Zset}\sigma_ke_k W^k(t)$ defines an $H$-valued Wiener
process.
The amplitudes $\sigma_k$ and $\sigma_{-k}$ need not agree.

We denote by $S$ the closed linear span of the forced Fourier modes in $H$
and by $S^\perp$ its orthogonal complement. Explicitly,
\begin{equation}\label{eq:forced-space}
 S\coloneqq\overline{\spanop\{e_k:k\in\Zset\}}^{\,H},
 \qquad
 S^\perp=\overline{\spanop
 \{e_j:j\in\Zset^c\}}^{\,H}.
\end{equation}
Since $\sigma_k>0$ for every $k\in\Zset$, $S$ is also the closure of the
range of $\sigma$ in $H$.
Let $\Pi_S$ denote the orthogonal projection of $H$ onto $S$.
Both $J_N$ and $\Pi_S$ act continuously on $\tH^1$
and extend by duality to bounded operators on $\tH^{-1}$.

We allow initial velocities in the full space $H$. Applying $\mathcal P$ to
\eqref{eq:ns-pressure} gives
\begin{equation}\label{eq:projected}
 \dd u(t)=\bigl[\Delta u(t)-B(u(t),u(t))\bigr]\,\dd t+\sigma\,\dd W(t).
\end{equation}

\subsection{Solutions and invariant measures}

We use the notion of solution in~\cite[Definition~2.4.1]{KS}.

\begin{definition}[Solution]\label{def:solution}
\setlength{\abovedisplayskip}{5pt plus 2pt minus 2pt}
\setlength{\belowdisplayskip}{5pt plus 2pt minus 2pt}
\looseness=-1
Let $T>0$ and let $u_0$ be an $H$-valued $\mathcal F_0$-measurable random
variable. An $(\mathcal F_t)$-adapted $H$-valued process $u$ is a
solution of~\eqref{eq:projected} on $[0,T]$ with initial velocity
$u_0$ if the following two conditions hold $\Prob$-a.s.
\begin{align}
 \textup{(i)}\quad &u\in C([0,T];H)\cap L^2(0,T;\tH^1).
     \label{eq:solution-class}\\
 \textup{(ii)}\quad &u(t)=u_0+\int_0^t\bigl[\Delta u(s)-B(u(s),u(s))\bigr]\,\dd s
       +\sum_{k\in\Zset}\sigma_ke_k W^k(t)
       \quad\text{in }\tH^{-1}\quad\text{for every }t\in[0,T].
     \notag
\end{align}
A solution is global if these conditions hold for every $T>0$.
If $\Law(u_0)=\mu$, we say that $u$ is a solution with initial
distribution $\mu$.
\end{definition}

Under~\eqref{eq:noise}, Kuksin and Shirikyan~\cite[Theorem~2.4.6]{KS}
proved that for every $H$-valued $\mathcal F_0$-measurable random
variable $u_0$, equation~\eqref{eq:projected} admits a pathwise unique
global solution with initial velocity $u_0$.

By~\cite[Proposition~2.4.7, (2.117)]{KS}, for every $T>0$ the solution
path $u|_{[0,T]}$ is a measurable function of $u_0$ and the noise path
$(\sigma W(t))_{0\le t\le T}$. Since $u_0$ is independent of the noise,
the path law depends on $u_0$ only through its distribution.

The solutions starting from deterministic initial velocities $x\in H$
form a Markov family~\cite[Section~2.4.1]{KS} with transition semigroup
$(P_t)_{t\ge0}$. For $u(0)=x$, a Borel set $A\subset H$, and a finite measure
$\mu$ on $H$, set
\begin{equation}\label{eq:transition-kernel}
 P_t(x,A)\coloneqq\Prob\{u(t)\in A\},\qquad
 (P_t^*\mu)(A)\coloneqq\int_H P_t(y,A)\,\mu(\dd y).
\end{equation}

A Borel probability measure $\mu$ on $H$ is invariant if
$P_t^*\mu=\mu$ for every $t\ge0$.
Under~\eqref{eq:noise}, Kuksin and Shirikyan~\cite[Theorem~2.5.5]{KS}
prove that $(P_t)_{t\ge0}$ admits an invariant probability measure.

For any Borel probability measure $\mu$ on $H$, let $u$ be the solution
with initial distribution $\mu$, enlarging the filtered probability
space if necessary.
If $\mu$ is invariant, $u$ is stationary by the Markov property.

\subsection{Path laws and time reversal}

\begin{samepage}
For $T>0$, write $\X_T\coloneqq C([0,T];H)$. For $0\le t\le T$, let
$\pi_t\colon\X_T\to H$ be the evaluation map $\pi_t(\omega)=\omega(t)$.
We define the forward law
$\PathP_T^\mu$, the reversal map $\Rev_T$, and the reversed law
$\PathQ_T^\mu$ by
\begin{equation}\label{eq:path-laws}
 \PathP_T^\mu\coloneqq\Law(u|_{[0,T]}),\qquad
 (\Rev_T\omega)(t)\coloneqq\omega(T-t),\qquad
 \PathQ_T^\mu\coloneqq\PathP_T^\mu\circ\Rev_T^{-1},
\end{equation}
where $P\circ F^{-1}$ denotes the image of the measure $P$ under the measurable map $F$.
\end{samepage}

Conditioning on $u_0$ gives
\[
 \PathP_T^\mu(A)=\int_H \PathP_T^{\delta_x}(A)\,\mu(\dd x),
 \qquad A\in\mathcal B(\X_T),
\]
where $\delta_x$ is the Dirac measure at $x$.
An invariant measure $\mu$ is reversible if $\PathP_T^\mu=\PathQ_T^\mu$
for every $T>0$.

For two finite measures $P$ and $Q$ on the same measurable space,
we write $P\ll Q$ if $P$ is absolutely continuous with respect to $Q$,
$P\sim Q$ if they are mutually absolutely continuous, and $P\perp Q$
if they are mutually singular.
$P\wedge Q$ denotes the largest measure dominated by both.
More precisely, $P\wedge Q$ is absolutely
continuous with respect to $P+Q$, and
\begin{equation}\label{eq:meet}
 \frac{\dd(P\wedge Q)}{\dd(P+Q)}
 \coloneqq\min\left\{\frac{\dd P}{\dd(P+Q)},
             \frac{\dd Q}{\dd(P+Q)}\right\}.
\end{equation}

For probability measures $P$ and $Q$ on $\X_T$, $P\wedge Q$ is a
subprobability measure, and $P\wedge Q=0$ if and only if $P\perp Q$.

\subsection{Fourier interactions and Ornstein--Uhlenbeck laws}\label{sec:ou-laws}

For a symmetric set $\Zset$, define the set of wave vectors generated
by nonzero quadratic interactions by
\begin{equation}\label{eq:interaction-set}
 \Jset(\Zset)\coloneqq\left\{k+\ell:k,\ell\in\Zset,\;
                  k^\perp\cdot\ell\ne0,\; |k|\ne|\ell|\right\}.
\end{equation}
Thus $\Jset(\Zset)=\varnothing$ if and only if $\Zset$ is contained in
a line through the origin or all $k\in\Zset$ have the same length. A
circle contains only finitely many lattice points, so an infinite
$\Zset$ with $\Jset(\Zset)=\varnothing$ must be collinear.
The next lemma shows how these two geometric configurations lead to $B(v,v)=0$.

\begin{lemma}[Geometric lemma]\label{lem:geometry}
Let $v\in\tH^1$. If the set
\[
 \{k\in\Z^2\setminus\{0\}:\ip{v}{e_k}\ne0\}
\]
is contained in a line through the origin or in a circle
centered at the origin, then
\[
 B(v,v)=0.
\]
\end{lemma}
\begin{proof}
Let $k,\ell\in\Z^2\setminus\{0\}$. By~\eqref{eq:fourier-basis}
and~\eqref{eq:biot-savart}, we have
\[
 \nabla f_k=k f_{-k},\qquad
 h_k=-\frac{1}{|k|^2}\nabla^\perp f_k,\qquad \curl h_k=f_k.
\]
For any smooth divergence-free vector field $u$ of zero spatial mean, we have
\[
 \curl B(u,u)=(u\cdot\nabla)\curl u.
\]
Applying this identity to
$h_k+h_\ell$, $h_k$ and $h_\ell$, and using
\[
 C(h_k,h_\ell)=B(h_k,h_\ell)+B(h_\ell,h_k)
\]
from~\eqref{eq:B-definition},
we obtain
\begin{equation}\label{eq:interaction}
 \begin{aligned}
 \curl C(h_k,h_\ell)
 &=(h_k\cdot\nabla)f_\ell+(h_\ell\cdot\nabla)f_k\\
 &=\left(\frac{1}{|\ell|^2}-\frac{1}{|k|^2}\right)
     \nabla^\perp f_k\cdot\nabla f_\ell\\
 &=\left(\frac{1}{|\ell|^2}-\frac{1}{|k|^2}\right)
     (k^\perp\cdot\ell)f_{-k}f_{-\ell}.
 \end{aligned}
\end{equation}
Since $f_{-k}f_{-\ell}\not\equiv0$ and $\BiotSavart\curl u=u$ for $u\in H$,
we deduce from~\eqref{eq:interaction} that
\[
 C(h_k,h_\ell)=0
 \quad\Longleftrightarrow\quad
 k^\perp\cdot\ell=0\quad\text{or}\quad |k|=|\ell|,
 \qquad k,\ell\in\Z^2\setminus\{0\}.
\]
For each $N$, $J_Nv$ is a finite linear combination of modes
$h_k$ with $|k|\le N$ and $\ip{v}{e_k}\ne0$.
By hypothesis, any two such wave vectors
$k,\ell$ are collinear or have the same length. Hence $C(h_k,h_\ell)=0$
for each such pair, and bilinearity gives
\[
 B(J_Nv,J_Nv)=\frac12 C(J_Nv,J_Nv)=0.
\]
Since $J_Nv\to v$ in $\tH^1$ and $B$ is continuous from
$\tH^1\times\tH^1$ to $\tH^{-1}$, we obtain $B(v,v)=0$.
This completes the proof.
\end{proof}

When $\Jset(\Zset)=\varnothing$, Lemma~\ref{lem:geometry}
gives $B(v,v)=0$ for every $v\in S\cap\tH^1$.
We therefore consider the Ornstein--Uhlenbeck process on $S$
associated with the linear part of~\eqref{eq:projected}.
Its stationary path law will serve as a reference measure
in Theorem~\ref{thm:main}(i). We define
\begin{equation}\label{eq:gaussian-variances}
 \gamma\coloneqq\Law\left(\sum_{k\in\Zset}X_ke_k\right),\qquad
 X_k\text{ independent},\qquad
 \Law(X_k)=N\!\left(0,\frac{\sigma_k^2}{2|k|^2}\right).
\end{equation}
The series converges in $L^2(\Omega;\tH^1)$ since
\[
 \frac12\sum_{k\in\Zset}(1+|k|^{-2})\sigma_k^2\le E_0.
\]
For $k\in\Zset$, let $X_k(\cdot)$ be the adapted solution of
\begin{equation}\label{eq:ou}
 \dd X_k(t)=-|k|^2X_k(t)\,\dd t+\sigma_k\,\dd W^k(t).
\end{equation}
By Da Prato and Zabczyk~\cite[Theorems~11.17 and~11.20]{DaPratoZabczyk2014},
the Gaussian measure $\gamma$ in~\eqref{eq:gaussian-variances} is the
unique invariant probability measure of the Ornstein--Uhlenbeck process on $S$.

Set
\[
 Z(t)\coloneqq\sum_{k\in\Zset}X_k(t)e_k
\]
where $X_k(0)=X_k$ for $k\in\Zset$ and the family $(X_k)_{k\in\Zset}$
is independent of $W$. Thus $\Law(Z(0))=\gamma$.
By~\eqref{eq:gaussian-variances} and~\eqref{eq:ou},
\[
 \E\norm{Z(t)-Z(s)}_{L^2}^2\le E_0|t-s|,
\]
so Gaussianity yields
\[
 \E\norm{Z(t)-Z(s)}_{L^2}^4\le 3E_0^2|t-s|^2.
\]
Kolmogorov's continuity theorem gives a continuous version of $Z$.
Since $\Law(Z(t))=\gamma$, \eqref{eq:gaussian-variances} gives
\[
 \E\int_0^T\norm{Z(t)}_{H^1}^2\,\dd t\le TE_0.
\]
Thus $Z\in C([0,T];S)\cap L^2(0,T;\tH^1)$ \mbox{$\Prob$-a.s.} for every $T>0$.
Multiplying~\eqref{eq:ou} by $e_k$ and summing over $k$ gives
\[
 \dd Z=\Delta Z\,\dd t+\sigma\,\dd W
\]
in $\tH^{-1}$.
We denote the law of $Z|_{[0,T]}$ on $C([0,T];H)$ by $\OU_T$.
In the notation $\gamma$ and $\OU_T$, we suppress the dependence on
$\Zset$ and the noise amplitudes.

\goodbreak
\begin{samepage}
\section{Main theorem}\label{sec:main}
We now state our main result.
\begin{theorem}\label{thm:main}
Assume~\eqref{eq:forcing-assumptions}--\eqref{eq:noise}. Let
$\mu$ be a Borel probability measure on $H$.
For every $T>0$, the path laws in~\eqref{eq:path-laws} have the
following properties.
\begin{enumerate}
\item Suppose that $\Jset(\Zset)=\varnothing$. Write the Lebesgue
decomposition of $\mu|_S$ with respect to $\gamma$ as
\[
 \mu|_S=f\gamma+\nu,\qquad f\ge0,\qquad \nu\perp\gamma.
\]
We extend a Borel version of $f$ by zero outside $S$. Then
\begin{subequations}
\begin{equation}\label{eq:main-endpoints}
 \PathP_T^\mu\wedge\PathQ_T^\mu
   =\min\{f\circ\pi_0,f\circ\pi_T\}\,\OU_T.
\end{equation}
In particular, $\PathP_T^\mu\perp\PathQ_T^\mu$ if and only if
$\mu|_S\perp\gamma$. If $\mu$ is invariant, then
\begin{equation}\label{eq:main-common}
 \mu|_S=\mu(S)\gamma,\qquad
 \PathP_T^\mu\wedge\PathQ_T^\mu=\mu(S)\OU_T.
\end{equation}
\end{subequations}
\item If $\Jset(\Zset)\ne\varnothing$, then
\begin{equation}\label{eq:singular}
 \PathP_T^\mu\perp\PathQ_T^\mu.
\end{equation}
\end{enumerate}
\end{theorem}
\end{samepage}

\section{Proof of the main theorem}\label{sec:proof}
In this section we prove 
Theorem~\ref{thm:main}. We divide the proof into several steps.
In Section~\ref{sec:unforced}, we show that $\PathP_T^\mu\wedge\PathQ_T^\mu$ is concentrated on paths along which every unforced Fourier
coordinate is constant. In Section~\ref{sec:vanishing-proof}, we use
quadratic variation to reduce the case $\Jset(\Zset)=\varnothing$ to
the Ornstein--Uhlenbeck process on $S$. We then determine the common part from the two endpoints. In Section~\ref{sec:unforced-proof}, a second quadratic variation argument gives mutual singularity when an interaction generates an unforced mode. In Section~\ref{sec:closed-proof},
we use relative entropy to obtain~\eqref{eq:entropy-martingale-bound} and then exploit
high-frequency Fourier interactions to prove mutual singularity for
$\varnothing\ne\Jset(\Zset)\subseteq\Zset$. Finally, in Section~\ref{sec:reversible},
we characterize the reversible invariant measures.

\subsection{Unforced Fourier modes and quadratic variations}\label{sec:unforced}

For $j\in\Z^2\setminus\{0\}$, define
\begin{equation}\label{eq:g}
 g_j(u)\coloneqq -|j|^2u_j
           +\int_{\T^2}(u\cdot\nabla e_j)\cdot u\,\dd x,
 \qquad u\in H.
\end{equation}
Since $e_j$ is smooth, $g_j$ is continuous on $H$.
For $u\in\tH^1$, integration by parts gives
\[
 g_j(u)=\langle\Delta u-B(u,u),e_j\rangle.
\]

\needspace{5\baselineskip}
Set
\begin{equation}\label{eq:Apm}
 A_\pm\coloneqq\left\{\omega\in\X_T:
  \omega_j(t)-\omega_j(0)=\pm\int_0^t g_j(\omega(s))\,\dd s
  \quad\text{for all }j\in\Zset^c,\ t\in[0,T]\right\}.
\end{equation}
Since both sides of the identity in~\eqref{eq:Apm} are continuous in $t$,
the sets $A_\pm$ remain unchanged if we restrict $t$ to
$\mathbb Q\cap[0,T]$ in their definition. For each fixed $j\in\Zset^c$
and $t\in[0,T]$, both sides depend continuously on $\omega\in\X_T$.
Hence $A_\pm$ are countable intersections of closed sets and are therefore Borel.
If $\Zset^c=\varnothing$, then $A_\pm=\X_T$.

The next proposition follows directly from the equations for the unforced modes
and the definition of time reversal.

\begin{proposition}\label{prop:unforced-paths}
Let $T>0$ and let $\mu$ be a Borel probability measure on $H$. Then
\begin{equation}\label{eq:full-measure}
 \PathP_T^\mu(A_+)=1,\qquad \PathQ_T^\mu(A_-)=1.
\end{equation}
In particular, $\PathP_T^\mu\wedge\PathQ_T^\mu$ is concentrated on
$A_+\cap A_-$. Moreover, for every $\omega\in A_+\cap A_-$ and every
$t\in[0,T]$, we have
\begin{align}
 &g_j(\omega(t))=0,\qquad j\in\Zset^c,\label{eq:g-zero}\\
 &(I-\Pi_S)\omega(t)=(I-\Pi_S)\omega(0).\label{eq:unforced-constant}
\end{align}
\end{proposition}
\begin{proof}
Testing~\eqref{eq:projected} against the unforced modes and using
$\Rev_T A_+=A_-$, we obtain~\eqref{eq:full-measure}.
Since the common part is dominated by both path laws, it is concentrated
on $A_+\cap A_-$.

Fix $\omega\in A_+\cap A_-$. For every $j\in\Zset^c$, both identities
in~\eqref{eq:Apm} hold. Hence
\[
 \omega_j(t)-\omega_j(0)
   =\int_0^t g_j(\omega(s))\,\dd s=0,
 \qquad 0\le t\le T.
\]
The continuity of the integrand gives~\eqref{eq:g-zero}.
Since $\omega(t)-\omega(0)$ is orthogonal to every unforced mode,
\eqref{eq:unforced-constant} follows.
\end{proof}

We denote by $D$ and $D^2$ the first and second Fr\'echet derivatives
on $H$, respectively. For a continuous real semimartingale $X$, we write
$[X]_t$ for its quadratic variation at time $t$.

\needspace{12\baselineskip}
We next use quadratic variation to show that if two forced modes
generate an unforced mode, there is zero probability that the
corresponding Fourier coordinate stays at its initial value
throughout $[0,T]$.

\begin{lemma}\label{lem:qv}
Let $T>0$, let $u$ be the solution of~\eqref{eq:projected} with initial distribution $\mu$,
and let $j\in\Zset^c$.
Then the following assertions hold.
\begin{enumerate}
\item The process $g_j(u(t))$ is a continuous semimartingale with quadratic variation
\begin{equation}\label{eq:first-qv}
 [g_j(u)]_t
  =\int_0^t\sum_{k\in\Zset}
          \sigma_k^2|Dg_j(u(s))[e_k]|^2\,\dd s.
\end{equation}
\item If $\ip{C(e_k,e_\ell)}{e_j}\ne0$ for some
$k,\ell\in\Zset$, then
\begin{equation}\label{eq:zero-event}
 \Prob\bigl\{u_j(t)=u_j(0)
 \text{ for every }t\in[0,T]\bigr\}=0.
\end{equation}
\end{enumerate}
\end{lemma}
\begin{proof}
We identify $Dg_j(u)$ with the gradient of $g_j$ in $H$, so
$Dg_j(u)[h]=\ip{Dg_j(u)}{h}$ for $h\in H$. By~\eqref{eq:g},
\begin{equation}\label{eq:hessian}
 \begin{aligned}
 Dg_j(u)&=\Delta e_j+\mathcal P((\nabla e_j+(\nabla e_j)^\top)u),\\
 D^2g_j[h,r]&=\ip{(\nabla e_j+(\nabla e_j)^\top)h}{r},
 \qquad h,r\in H.
 \end{aligned}
\end{equation}
Since $e_j$ is smooth, $Dg_j$ is Lipschitz on both $H$ and $\tH^1$.
For $h,r\in\tH^1$, we have $D^2g_j[h,r]=-\langle C(h,r),e_j\rangle$.
In particular, $D^2g_j[e_k,e_k]=0$ by Lemma~\ref{lem:geometry}.

We first show that
\begin{equation}\label{eq:ito-ge}
 \dd g_j(u)
  =\langle\Delta u-B(u,u),Dg_j(u)\rangle\,\dd t
   +\sum_{k\in\Zset}\sigma_kDg_j(u)[e_k]\,\dd W^k.
\end{equation}
Applying It\^o's formula to $g_j(J_Nu)$ gives~\eqref{eq:ito-ge} with
$g_j(u)$ and $Dg_j(u)$ replaced by $g_j(J_Nu)$ and $J_NDg_j(J_Nu)$,
respectively. The It\^o correction vanishes since $J_Ne_k\in\{0,e_k\}$.
By~\eqref{eq:solution-class} and~\eqref{eq:hessian}, $\Prob$-a.s.,
\[
 J_Nu\to u,\qquad J_NDg_j(J_Nu)\to Dg_j(u)
 \quad\text{in } C([0,T];H)\cap L^2(0,T;\tH^1).
\]
Since $\Delta u-B(u,u)\in L^2(0,T;\tH^{-1})$ by~\eqref{eq:energy-cancellation},
the drift converges in $L^1(0,T)$. For the difference $M_N$ of the two
stochastic integrals, \eqref{eq:noise} gives
\[
 [M_N]_T\le E_0\int_0^T\norm{J_NDg_j(J_Nu)-Dg_j(u)}_{L^2}^2\,\dd t
 \longrightarrow0\qquad\Prob\text{-a.s.}
\]
Stopping $M_N$ when its quadratic variation reaches $\delta>0$ and
applying Doob's inequality, we obtain, for every $\varepsilon>0$,
\[
 \Prob\left(\sup_{0\le t\le T}|M_N(t)|>\varepsilon\right)
 \le\Prob([M_N]_T\ge\delta)+\frac{\delta}{\varepsilon^2}.
\]
Letting $N\to\infty$ and then $\delta\downarrow0$ proves~\eqref{eq:ito-ge},
which gives~\eqref{eq:first-qv}.

For~(ii), fix $k,\ell$ as in the hypothesis. Since $\ip{\Delta e_j}{e_k}=0$,
\eqref{eq:hessian} shows that $u\mapsto Dg_j(u)[e_k]$ is linear with gradient
$\mathcal P((\nabla e_j+(\nabla e_j)^\top)e_k)$.
Testing~\eqref{eq:projected} against this smooth vector field gives
\begin{equation}\label{eq:second-qv}
 \bigl[Dg_j(u(\cdot))[e_k]\bigr]_T
 =T\sum_{p\in\Zset}\sigma_p^2|D^2g_j[e_p,e_k]|^2
 \ge T\sigma_\ell^2|\ip{C(e_k,e_\ell)}{e_j}|^2>0.
\end{equation}

For any continuous real semimartingale $X$, $[X]_T=0$ almost surely on
the event that $X$ is constant on $[0,T]$. Indeed, the sums of squared
increments along uniform partitions vanish on this event and converge
in probability to $[X]_T$.

On the event in~\eqref{eq:zero-event}, $g_j(u(\cdot))\equiv0$ $\Prob$-a.s.
by~\eqref{eq:projected} and continuity. It follows from~\eqref{eq:first-qv} that
\[
 0=[g_j(u)]_T\ge\sigma_k^2\int_0^T|Dg_j(u(s))[e_k]|^2\,\dd s.
\]
Thus $Dg_j(u(t))[e_k]=0$ for all $t$ by continuity,
so its quadratic variation also vanishes. This contradicts~\eqref{eq:second-qv}
and proves~\eqref{eq:zero-event}.
\end{proof}

\subsection{Proof of Theorem~\ref{thm:main}(i)}
\label{sec:vanishing-proof}

By Proposition~\ref{prop:unforced-paths}, the $S^\perp$ component of every
path in $A_+\cap A_-$ is constant. When $\Jset(\Zset)=\varnothing$, we
combine~\eqref{eq:first-qv} with
Lemma~\ref{lem:geometry} and the identity $\langle B(u,u),u\rangle=0$
in~\eqref{eq:energy-cancellation} to show
that this component vanishes for $\PathP_T^\mu$-almost every such path.

\begin{lemma}\label{lem:rigidity}
If $\Jset(\Zset)=\varnothing$, then
\begin{equation}\label{eq:rigidity}
 \PathP_T^\mu\bigl((A_+\cap A_-)\setminus C([0,T];S)\bigr)=0.
\end{equation}
\end{lemma}
\begin{proof}
\setlength{\abovedisplayskip}{5pt plus 2pt minus 2pt}
\setlength{\belowdisplayskip}{5pt plus 2pt minus 2pt}
Let $u$ be the solution of~\eqref{eq:projected} with initial distribution $\mu$.
We argue $\Prob$-a.s. on the event $\{u|_{[0,T]}\in A_+\cap A_-\}$.
By~\eqref{eq:g-zero}, $g_j(u(\cdot))\equiv0$ for every $j\in\Zset^c$.
As in the proof of Lemma~\ref{lem:qv}, \eqref{eq:first-qv} and continuity give
\[
 Dg_j(u(t))[e_k]=0,\qquad j\in\Zset^c,\quad k\in\Zset,\quad t\in[0,T].
\]
The exceptional null set can be chosen independently of $j$ and $k$
since the sets of modes are countable.

By~\eqref{eq:solution-class}, we may fix $t$ with $u(t)\in\tH^1$. Write $u(t)=u_S+u_\perp$,
where $u_S=\Pi_Su(t)$ and $u_\perp=(I-\Pi_S)u(t)$.
Both components belong to $\tH^1$. Since $Dg_j(u(t))$ is continuous
on $H$ and vanishes on the forced modes, $Dg_j(u(t))[u_S]=0$.
The Taylor expansion of the quadratic polynomial $g_j$ is exact.
By~\eqref{eq:hessian} and Lemma~\ref{lem:geometry}, for every $j\in\Zset^c$,
\[
 \begin{aligned}
 g_j(u_\perp)
 &=g_j(u(t))-Dg_j(u(t))[u_S]+\tfrac12D^2g_j[u_S,u_S]\\
 &=-\langle B(u_S,u_S),e_j\rangle=0.
 \end{aligned}
\]
Since the unforced modes span a dense subspace of $S^\perp\cap\tH^1$
in the $H^1$ norm and $\Delta$ commutes with $\Pi_S$, we obtain
\begin{equation}\label{eq:v-equation}
 \Delta u_\perp-(I-\Pi_S)B(u_\perp,u_\perp)=0.
\end{equation}
Pairing~\eqref{eq:v-equation} with $u_\perp$ and using~\eqref{eq:energy-cancellation}
gives
\[
 -\norm{\nabla u_\perp}_{L^2}^2=\langle B(u_\perp,u_\perp),u_\perp\rangle=0.
\]
Hence $u_\perp=0$ by the zero mean condition. By~\eqref{eq:unforced-constant},
$u(s)\in S$ for every $s\in[0,T]$, proving~\eqref{eq:rigidity}.
\end{proof}

\begin{lemma}\label{lem:ou-restriction}
If $\Jset(\Zset)=\varnothing$, then for every $x\in S$,
the solution $u$ of~\eqref{eq:projected} with $u(0)=x$
satisfies, $\Prob$-a.s., $u\in C([0,T];S)$ for every $T>0$, and
its coordinates $(u_k)_{k\in\Zset}$ solve the
Ornstein--Uhlenbeck system~\eqref{eq:ou}.
This system has $\gamma$ as its unique invariant probability measure on $S$.
Moreover, $\OU_T\circ\Rev_T^{-1}=\OU_T$ for every $T>0$.
\end{lemma}
\begin{proof}
Enlarging the filtered probability space if necessary, let $Z$ be the stationary
Ornstein--Uhlenbeck process of Section~\ref{sec:ou-laws} driven by the same
Wiener process $W$.
For $x\in S$, let
\[
 u(t)=Z(t)+e^{t\Delta}(x-Z(0)).
\]
For $y\in S$, Fourier expansion gives
$e^{\cdot\Delta}y\in C([0,T];S)$ and
\[
 \int_0^T\norm{e^{t\Delta}y}_{H^1}^2\,\dd t\le\norm{y}_{L^2}^2.
\]
Taking $y=x-Z(0)$, we obtain
$u\in C([0,T];S)\cap L^2(0,T;\tH^1)$ $\Prob$-a.s. This adapted process
solves
\[
 \dd u=\Delta u\,\dd t+\sigma\,\dd W
\]
with $u(0)=x$.
By Lemma~\ref{lem:geometry}, $B(u,u)=0$ almost everywhere in time, so $u$
also solves~\eqref{eq:projected}. Pathwise uniqueness identifies this process
with the solution in the statement. Taking its $e_k$-coordinate for each
$k\in\Zset$ yields~\eqref{eq:ou}, whose unique invariant measure is $\gamma$
by Section~\ref{sec:ou-laws}.
The coordinates of $Z$ are independent centered Gaussian processes with
covariances
\[
 \frac{\sigma_k^2 e^{-|k|^2|t-s|}}{2|k|^2}.
\]
Hence $Z$ and $\Rev_T Z$ have the same law.
This proves $\OU_T\circ\Rev_T^{-1}=\OU_T$, completing the proof of the lemma.
\end{proof}

\begin{proof}[Proof of Theorem~\ref{thm:main}(i)]
\setlength{\abovedisplayskip}{7pt plus 2pt minus 2pt}
\setlength{\belowdisplayskip}{7pt plus 2pt minus 2pt}
Suppose that $\Jset(\Zset)=\varnothing$.
By Proposition~\ref{prop:unforced-paths} and Lemma~\ref{lem:rigidity},
$\PathP_T^\mu\wedge\PathQ_T^\mu$ is supported on
$C([0,T];S)$. Since $\Rev_T^2=\mathrm{id}$, \eqref{eq:path-laws} gives
\[
 (\PathP_T^\mu\wedge\PathQ_T^\mu)\circ\Rev_T^{-1}
 =\PathQ_T^\mu\wedge\PathP_T^\mu
 =\PathP_T^\mu\wedge\PathQ_T^\mu.
\]
By Lemma~\ref{lem:ou-restriction}, the restriction of $\PathP_T^\mu$ to
$C([0,T];S)$ is the Ornstein--Uhlenbeck path measure with initial measure $\mu|_S$.

For $k\in\Zset$, set
\[
 a_k=e^{-|k|^2T},\qquad
 \lambda_k=\frac{\sigma_k^2}{2|k|^2}(1-a_k^2).
\]
For $x\in S$, \eqref{eq:ou} gives $P_T(x,\cdot)=\Law(e^{T\Delta}x+Y)$, where the
coordinates of $Y$ are independent centered Gaussian variables with
variances $\lambda_k$. Consider the Borel linear subspace
\[
 D_T=\{x\in S:c_T(x)<\infty\},\qquad
 c_T(x)=\sum_{k\in\Zset}\frac{a_k^2x_k^2}{\lambda_k}.
\]
Since $\sum_k a_k^2<\infty$ and $a_k\le e^{-T}<1$, Fubini's theorem gives
\[
 \int_S c_T\,\dd\gamma=\sum_k\frac{a_k^2}{1-a_k^2}<\infty,\qquad
 \E c_T(Y)=\sum_k a_k^2<\infty.
\]
In particular, $\gamma(D_T)=1$ and $Y\in D_T$ almost surely.

The Ornstein--Uhlenbeck representation and time reversal therefore give, for
$(\PathP_T^\mu\wedge\PathQ_T^\mu)$-almost every path,
\[
 \pi_T-e^{T\Delta}\pi_0\in D_T,\qquad \pi_0-e^{T\Delta}\pi_T\in D_T.
\]
The operators $e^{T\Delta}$ and $(I-e^{2T\Delta})^{-1}$ preserve $D_T$
since their diagonal entries are uniformly bounded. Hence
\[
 (I-e^{2T\Delta})\pi_0
 =(\pi_0-e^{T\Delta}\pi_T)+e^{T\Delta}(\pi_T-e^{T\Delta}\pi_0)\in D_T,
\]
so $\pi_0\in D_T$ and, by symmetry, $\pi_T\in D_T$.

For $x\in D_T$, set
\[
 v_k(s)=\frac{a_kx_k}{\lambda_k}\sigma_k e^{-|k|^2(T-s)},\qquad 0\le s\le T.
\]
Then
\[
 \int_0^T\sum_{k\in\Zset}|v_k(s)|^2\,\dd s=c_T(x)<\infty,\qquad
 \int_0^T\sigma_k e^{-|k|^2(T-s)}v_k(s)\,\dd s=a_kx_k.
\]
In the representation $Y_k=\int_0^T\sigma_k e^{-|k|^2(T-s)}\,\dd W^k(s)$,
the shift $W^k\mapsto W^k+\int_0^\cdot v_k(s)\,\dd s$ therefore translates
$Y$ by $e^{T\Delta}x$. By Girsanov's theorem~\cite[Chapter~10]{DaPratoZabczyk2014},
$P_T(x,\cdot)\sim P_T(0,\cdot)$.
Since $\gamma$ is invariant and $\gamma(D_T)=1$,
\[
 \gamma=\int_{D_T}P_T(y,\cdot)\,\gamma(\dd y)\sim P_T(0,\cdot).
\]

Choose a Borel set $N\subset S$ such that $\gamma(N)=0$ and
$\nu(S\setminus N)=0$. Using $\pi_0\in D_T$ almost everywhere under the
common part and $P_T(x,N)=0$ for all $x\in D_T$, we obtain
\[
 (\PathP_T^\mu\wedge\PathQ_T^\mu)(\pi_T\in N)
 \le \PathP_T^\mu(\pi_0\in D_T,\,\pi_T\in N)
 =\int_{D_T} P_T(x,N)\,\mu(\dd x)=0.
\]
By time reversal, $(\PathP_T^\mu\wedge\PathQ_T^\mu)(\pi_0\in N)=0$.
Since $\mu|_{S\setminus N}=f\gamma$ and
$\OU_T\circ\Rev_T^{-1}=\OU_T$, conditioning on the initial velocity gives
\[
 \PathP_T^\mu|_{\{\pi_0\in S\setminus N\}}=(f\circ\pi_0)\OU_T,\qquad
 \PathQ_T^\mu|_{\{\pi_T\in S\setminus N\}}=(f\circ\pi_T)\OU_T.
\]
Since the common part is concentrated on paths with both endpoints in $S\setminus N$,
\[
 \PathP_T^\mu\wedge\PathQ_T^\mu
 \le \bigl[(f\circ\pi_0)\OU_T\bigr]\wedge\bigl[(f\circ\pi_T)\OU_T\bigr]
 \le \PathP_T^\mu\wedge\PathQ_T^\mu.
\]
Hence~\eqref{eq:main-endpoints} follows from~\eqref{eq:meet}.

If $\mu|_S\perp\gamma$, then $f=0$ $\gamma$-almost everywhere and
$\PathP_T^\mu\wedge\PathQ_T^\mu=0$.
Otherwise, choose $\delta>0$ such that $B=\{x\in S:f(x)\ge\delta\}$
has positive $\gamma$-measure. Then $P_T(x,B)>0$ for every $x\in D_T$
and hence
\[
 (\PathP_T^\mu\wedge\PathQ_T^\mu)(C([0,T];S))
 \ge\delta\,\OU_T(\pi_0\in B,\,\pi_T\in B)
 =\delta\int_{B\cap D_T}P_T(x,B)\,\gamma(\dd x)>0.
\]

Finally, if $\mu$ is invariant, the invariance of $S$ gives, for every $t>0$,
\begin{equation}\label{eq:no-inflow}
 P_t^*(\mu|_S)\le (P_t^*\mu)|_S=\mu|_S.
\end{equation}
Both measures have the same total mass $\mu(S)$, so equality holds.
If $\mu(S)>0$, Lemma~\ref{lem:ou-restriction} gives $\mu|_S/\mu(S)=\gamma$.
Thus $\mu|_S=\mu(S)\gamma$ in all cases, and~\eqref{eq:main-common}
follows from~\eqref{eq:main-endpoints}.
\end{proof}

\subsection[The case J(\Zsettitle) is nonempty and not contained in \Zsettitle]{The case $\varnothing\ne\Jset(\Zset)\not\subseteq\Zset$}
\label{sec:unforced-proof}

\begin{proposition}\label{prop:unforced-singularity}
If $\Jset(\Zset)\not\subseteq\Zset$, then
$\PathP_T^\mu\perp\PathQ_T^\mu$ for every Borel probability measure $\mu$
on $H$ and every $T>0$.
\end{proposition}
\begin{proof}
By assumption, there exist $k,\ell\in\Zset$ such that
\[
 k^\perp\cdot\ell\ne0,\qquad |k|\ne|\ell|,\qquad k+\ell\notin\Zset.
\]
Since $\Zset=-\Zset$, we have $\pm(k+\ell)\in\Zset^c$.
By the product formulas for sines and cosines, $f_{-k}f_{-\ell}$ contains
$f_j$ with coefficient $\pm\tfrac12$ for some $j\in\{k+\ell,-(k+\ell)\}$.
It follows from~\eqref{eq:interaction} that
\[
 \bigl(\curl C(h_k,h_\ell),f_j\bigr)_{L^2}\ne0.
\]
Applying $\BiotSavart$ to $\curl C(h_k,h_\ell)$ and using
$\BiotSavart f_j=h_j=\norm{h_j}_{L^2}e_j$ and bilinearity, we obtain
\[
 \ip{C(e_k,e_\ell)}{e_j}\ne0.
\]
By Proposition~\ref{prop:unforced-paths}, the $j$th Fourier coordinate is constant on
every path in $A_+\cap A_-$. Thus~\eqref{eq:zero-event} gives
\[
 \PathP_T^\mu(A_+\cap A_-)=0.
\]
It follows from~\eqref{eq:full-measure} that
$\PathP_T^\mu(A_-)=0$ and $\PathQ_T^\mu(A_-)=1$.
\end{proof}

\subsection[The case J(\Zsettitle) is nonempty and contained in \Zsettitle]{The case $\varnothing\ne\Jset(\Zset)\subseteq\Zset$}
\label{sec:closed-proof}

In the remaining case of Theorem~\ref{thm:main}(ii), interactions between
forced modes generate only forced modes. If the common part is nonzero,
its invariance under time reversal constrains the drift in these modes.
We shall see that high-frequency interactions then force one of these
Fourier coordinates to vanish almost surely under the time-averaged law
in~\eqref{eq:symmetric-localization}, contradicting~\eqref{eq:entropy-ibp}.

For $k\in\Zset$, we write
\begin{equation}\label{eq:normalized-derivatives}
 \beta_k(u)\coloneqq\frac{g_k(u)}{\sigma_k},\qquad
 D_k f(u)\coloneqq Df(u)[\sigma_ke_k].
\end{equation}

\begin{lemma}\label{lem:entropy-ibp}
Let $T>0$ and let $u$ be the solution of~\eqref{eq:projected} with initial distribution $\mu$.
Let $P$ be its law on $\X_T$ and set
$Q\coloneqq P\circ\Rev_T^{-1}$. Suppose $P\wedge Q\ne0$. Then there exist a constant
$M>0$, a probability measure $\rho$ on $H$ supported on
$\{\norm{u}_{L^2}\le M\}$, and $v=(v_k)_{k\in\Zset}\in L^2(\rho;\ellnoise)$
such that
\begin{equation}\label{eq:entropy-ibp}
 \int D_k f\,\dd \rho=-2\int f(\beta_k+v_k)\,\dd \rho,
       \qquad k\in\Zset,
\end{equation}
for every smooth bounded Fourier cylinder function $f$ on $H$ with bounded
derivatives. Here a Fourier cylinder function may depend on any finite collection
of real Fourier coordinates, including unforced ones.
The identity also holds for $f=\phi \beta_\ell$, where
$\ell\in\Zset$ and $\phi$ is any smooth bounded Fourier cylinder function.
\end{lemma}
\begin{proof}
\setlength{\abovedisplayskip}{7pt plus 2pt minus 2pt}
\setlength{\belowdisplayskip}{7pt plus 2pt minus 2pt}
Testing~\eqref{eq:projected} against $e_k$ for $k\in\Zset$ gives
\begin{equation}\label{eq:normalized-coordinates}
 \dd u_k(t)=g_k(u(t))\,\dd t+\sigma_k\,\dd W^k(t).
\end{equation}
Let $E_M\coloneqq\{\omega:\sup_{0\le t\le T}\norm{\omega(t)}_{L^2}\le M\}$.
Since $E_M\uparrow\X_T$, we may choose $M>0$ with $(P\wedge Q)(E_M)>0$. Set
\begin{equation}\label{eq:symmetric-localization}
 R\coloneqq\frac{(P\wedge Q)|_{E_M}}{(P\wedge Q)(E_M)},\qquad
 \rho\coloneqq\frac1T\int_0^T(R\circ\pi_t^{-1})\,\dd t.
\end{equation}
Then $\rho$ is supported on $\{\norm{u}_{L^2}\le M\}$.
Since $P\wedge Q\le P$ and $\Rev_T$ preserves both $P\wedge Q$ and $E_M$,
\begin{equation}\label{eq:reversal-entropy}
 R\circ\Rev_T^{-1}=R,\qquad
 H(R\mid P)\coloneqq\E_R\log\frac{\dd R}{\dd P}
 \le-\log\bigl((P\wedge Q)(E_M)\bigr)<\infty.
\end{equation}

Let $\psi=(\psi_i)_{i\in\Zset}$ have finitely many nonzero components,
each a smooth bounded Fourier cylinder function with bounded derivatives.
Consider the Stratonovich integral
\[
 I_\psi(u)\coloneqq\sum_i\int_0^T
     \frac{\psi_i(u(t))}{\sigma_i}\circ\dd u_i(t).
\]
The trapezoidal sums on uniform partitions change sign under $\Rev_T$
and converge in probability to $I_\psi$ since the Fourier coordinates
are continuous semimartingales. Taking a $P$-a.s. convergent subsequence
and setting the limit to zero where it does not exist gives a Borel version
on $\X_T$ satisfying $I_\psi\circ\Rev_T=-I_\psi$.

By~\eqref{eq:normalized-coordinates},
$\dd[\psi_i(u),u_i]_t=\sigma_i D_i\psi_i(u(t))\,\dd t$. Hence
\[
 I_\psi(u)=\sum_i\int_0^T\psi_i(u(t))\,\dd W^i(t)
 +\int_0^T\sum_i\left(\psi_i\beta_i+\tfrac12D_i\psi_i\right)(u(t))\,\dd t.
\]
The It\^o integral is square integrable under $\Prob$, and the time integral
is bounded on $E_M$ by~\eqref{eq:g}. Since $\dd R/\dd P$ is bounded,
$I_\psi\in L^1(R)$. Its antisymmetry and~\eqref{eq:reversal-entropy}
give $\E_R I_\psi=0$.
Since $\psi$ is bounded, the exponential martingale identity gives,
for every $\lambda\in\R$,
\[
 \E_P\exp\left\{\lambda I_\psi-\int_0^T\sum_i
 \left[\lambda\left(\psi_i\beta_i+\tfrac12D_i\psi_i\right)
       +\tfrac{\lambda^2}{2}|\psi_i|^2\right](u(t))\,\dd t\right\}=1.
\]
Applying the entropy inequality $\E_R F\le H(R\mid P)+\log\E_P e^F$
(see~\cite[Section~3]{Leonard2012}) to the exponent and
using $\E_R I_\psi=0$ and~\eqref{eq:symmetric-localization}, we obtain
\[
 -\lambda\int\sum_i\left(\psi_i\beta_i+\tfrac12D_i\psi_i\right)\dd\rho
 \le\frac{H(R\mid P)}{T}+\frac{\lambda^2}{2}\norm{\psi}_{L^2(\rho;\ellnoise)}^2.
\]
Optimizing over $\lambda$ yields
\begin{equation}\label{eq:entropy-martingale-bound}
 \left|\int\sum_i\left(\psi_i\beta_i+\tfrac12D_i\psi_i\right)\dd\rho\right|
 \le\sqrt{\frac{2H(R\mid P)}{T}}\,\norm{\psi}_{L^2(\rho;\ellnoise)}.
\end{equation}

These test functions are dense in $L^2(\rho;\ellnoise)$ since the Fourier
coordinates generate the Borel $\sigma$-algebra of $H$.
By~\eqref{eq:entropy-martingale-bound}, the map
$\psi\mapsto\int\sum_i(\psi_i\beta_i+\tfrac12D_i\psi_i)\,\dd\rho$
extends to a bounded linear functional on $L^2(\rho;\ellnoise)$.
The Riesz representation theorem gives $v\in L^2(\rho;\ellnoise)$ such that
\begin{equation}\label{eq:entropy-representation}
 \int\sum_i\left(\psi_i\beta_i+\tfrac12D_i\psi_i\right)\dd\rho
 =-\int\sum_i\psi_i v_i\,\dd\rho
\end{equation}
and
\begin{equation}\label{eq:entropy-error}
 \sum_{i\in\Zset}\norm{v_i}_{L^2(\rho)}^2\le\frac{2H(R\mid P)}{T}.
\end{equation}
Taking $\psi_k=f$ and $\psi_i=0$ for $i\ne k$ in~\eqref{eq:entropy-representation}
gives~\eqref{eq:entropy-ibp}.

For $f=\phi\beta_\ell$, apply~\eqref{eq:entropy-ibp} to
$f_N(u)\coloneqq\chi(\norm{J_Nu}_{L^2}^2)f(J_Nu)$, where
$\chi\in C_c^\infty(\R)$ equals one near $[0,M^2]$.
For all sufficiently large $N$, $J_Ne_k=e_k$, so on the support of $\rho$,
$f_N(u)=f(J_Nu)$ and $D_kf_N(u)=(D_kf)(J_Nu)$.
By~\eqref{eq:g} and~\eqref{eq:normalized-derivatives}, $f$ and $D_kf$
are continuous and bounded on the ball of radius $M$.
Since $\beta_k+v_k\in L^1(\rho)$, dominated convergence gives the result.
\end{proof}

To eliminate the product $\beta_k\beta_\ell$, we apply~\eqref{eq:entropy-ibp}
in two Fourier directions and subtract the resulting identities.
For distinct $k,\ell\in\Zset$, set
\begin{equation}\label{eq:weighted-curl}
 \Gamma_{k,\ell}\coloneqq D_\ell \beta_k-D_k \beta_\ell.
\end{equation}

\begin{lemma}\label{lem:curl-bound}
Assume the conclusions of Lemma~\ref{lem:entropy-ibp}. Then for every $k\in\Zset$,
\begin{equation}\label{eq:drift-L2-bound}
 \norm{\beta_k}_{L^2(\rho)}
          \le\frac{|k|}{\sqrt{2}}+\norm{v_k}_{L^2(\rho)}.
\end{equation}

For distinct $k,\ell\in\Zset$ and every smooth bounded Fourier
cylinder function $\phi$ satisfying $D_k\phi=D_\ell\phi=0$, we have
\begin{equation}\label{eq:curl-bound}
 \left|\int\phi\Gamma_{k,\ell}\,\dd \rho\right|
   \le2\norm{\phi}_\infty
       \bigl(\norm{\beta_\ell}_{L^2(\rho)}\norm{v_k}_{L^2(\rho)}
             +\norm{\beta_k}_{L^2(\rho)}\norm{v_\ell}_{L^2(\rho)}\bigr).
\end{equation}
\end{lemma}
\begin{proof}
Let $k,\ell\in\Zset$ and let $\phi$ be a smooth bounded Fourier cylinder
function satisfying $D_k\phi=0$. Applying~\eqref{eq:entropy-ibp} to
$f=\phi\beta_\ell$ gives
\begin{equation}\label{eq:curl-ibp}
 \int\phi D_k\beta_\ell\,\dd\rho
 =-2\int\phi\beta_\ell(\beta_k+v_k)\,\dd\rho.
\end{equation}
By~\eqref{eq:g} and~\eqref{eq:normalized-derivatives},
\[
 \begin{aligned}
 D_k \beta_k(u)=Dg_k(u)[e_k]
  &=-|k|^2+\int_{\T^2}(e_k\cdot\nabla e_k)\cdot u\,\dd x
      +\frac12\int_{\T^2}u\cdot\nabla|e_k|^2\,\dd x\\
  &=-|k|^2,
 \end{aligned}
\]
since $e_k\cdot\nabla e_k=0$ and $\diver u=0$.
Taking $\ell=k$ and $\phi=1$ in~\eqref{eq:curl-ibp}, we obtain
\[
 \norm{\beta_k}_{L^2(\rho)}^2
 =\frac{|k|^2}{2}-\int\beta_k v_k\,\dd\rho,
\]
which gives~\eqref{eq:drift-L2-bound} by the Cauchy--Schwarz inequality.

For $k\ne\ell$ and $D_k\phi=D_\ell\phi=0$, subtracting~\eqref{eq:curl-ibp}
from the same identity with $k$ and $\ell$ interchanged gives
\begin{equation}\label{eq:curl-identity}
 \int\phi\Gamma_{k,\ell}\,\dd \rho
   =2\int\phi(\beta_\ell v_k-\beta_k v_\ell)\,\dd \rho.
\end{equation}
Another application of the Cauchy--Schwarz inequality yields~\eqref{eq:curl-bound}.
\end{proof}

By~\eqref{eq:entropy-error}, $\norm{v_i}_{L^2(\rho)}\to0$ as $|i|\to\infty$.
To exploit this in~\eqref{eq:curl-bound}, we choose high frequencies
$i_n,j_n$ with fixed difference $k=i_n-j_n$ so as to isolate $u_k$
in $\Gamma_{i_n,-j_n}$. We first compute the relevant Fourier coefficients.

For $a,b,m\in\Z^2\setminus\{0\}$, we take the $f_m$-coefficient
in~\eqref{eq:interaction}. Since $\BiotSavart f_m=h_m$ and
$\norm{f_m}_{L^2}^2=2\pi^2$, \eqref{eq:normalized-basis} gives
\begin{equation}\label{eq:interaction-coefficient}
 \ip{C(e_a,e_b)}{e_m}
 =\frac{(a^\perp\cdot b)(|a|^2-|b|^2)}
       {\sqrt{2}\pi |a|\,|b|\,|m|}
  \frac{\ip{f_{-a}f_{-b}}{f_m}_{L^2}}{2\pi^2}.
\end{equation}

\begin{lemma}\label{lem:frequency-chain}
Suppose $\varnothing\ne\Jset(\Zset)\subseteq\Zset$. There are
$k,\ell\in\Zset$ in the first case of~\eqref{eq:fourier-basis} with
$k^\perp\cdot\ell\ne0$, $|k|\ne|\ell|$ and $k\cdot\ell\ge0$ such that
\begin{equation}\label{eq:frequency-chain}
 j_n\coloneqq k+n\ell\in\Zset,\qquad
 i_n\coloneqq j_n+k\in\Zset,\qquad n\ge1.
\end{equation}
The wave vectors $\{j_n,i_n:n\ge1\}$ are pairwise distinct up to sign and
distinct from $\pm k$. Moreover, $p_n\coloneqq i_n+j_n\in\Zset$.

For each $n\ge1$, the function $\Gamma_{i_n,-j_n}$ defined
in~\eqref{eq:weighted-curl} has the form
\begin{equation}\label{eq:fourier-curl}
 \Gamma_{i_n,-j_n}(u)=-A_n u_k-B_n u_{p_n},\qquad u\in H,
\end{equation}
with constants $A_n,B_n\in\R$. There are constants $c,C>0$,
depending only on $k,\ell$, such that
for all sufficiently large $n$,
\begin{equation}\label{eq:frequency-estimates}
 |A_n|\ge cn,\qquad
 |B_n/A_n|\le C/n,\qquad
 |i_n|+|j_n|\le Cn.
\end{equation}
\end{lemma}
\begin{proof}
Choose $a,b\in\Zset$ with $a^\perp\cdot b\ne0$ and $|a|\ne|b|$.
By symmetry, we may change the sign of $b$ so that $a\cdot b\ge0$
and then reverse both signs if necessary so that
$k\coloneqq a+b$ lies in the first case of~\eqref{eq:fourier-basis}.
At least one summand, which we denote by $\ell$, satisfies the same condition.
Then $k\in\Jset(\Zset)\subseteq\Zset$, $k^\perp\cdot\ell\ne0$,
$k\cdot\ell>0$ and $|k|>|\ell|$.

For $j_n,i_n,p_n$ as in the statement, we have
\[
 |p_n|>|i_n|>|j_n|>|k|>|\ell|,\qquad
 j_n^\perp\cdot\ell=k^\perp\cdot\ell,\qquad
 i_n^\perp\cdot j_n=k^\perp\cdot j_n=n k^\perp\cdot\ell.
\]
Thus $\Jset(\Zset)\subseteq\Zset$ gives $j_n\in\Zset$ by induction
and then $i_n,p_n\in\Zset$. In the basis $k,\ell$, the coordinates
of $k,j_n,i_n,p_n$ are $(1,0),(1,n),(2,n),(3,2n)$, respectively,
which proves the required distinctness up to sign.

Fix $n$ and write $i=i_n$, $j=j_n$, $p=p_n$ and
$r_n=\sigma_{-j}/\sigma_i$. For a finite Fourier sum $u$,
\eqref{eq:g}, \eqref{eq:normalized-derivatives} and~\eqref{eq:weighted-curl} give
\begin{equation}\label{eq:gamma-pairings}
 \Gamma_{i,-j}(u)=-r_n\ip{C(u,e_{-j})}{e_i}
                    +r_n^{-1}\ip{C(u,e_i)}{e_{-j}}.
\end{equation}
Since $i,j,k,p$ all lie in the first case of~\eqref{eq:fourier-basis},
the identities $i-j=k$ and $i+j=p$ give
\begin{equation}\label{eq:mode-products}
 2f_if_j=f_{-k}-f_{-p},\qquad
 2f_{-i}f_{-j}=f_{-k}+f_{-p}.
\end{equation}
For $u=e_q$, the two pairings in~\eqref{eq:gamma-pairings}
involve the inner products of $f_{-q}$ with $f_if_j$ and
$f_{-i}f_{-j}$, respectively, by~\eqref{eq:interaction-coefficient}.
Hence both vanish unless $q=k$ or $q=p$. For these two values of $q$,
using~\eqref{eq:mode-products} together with
\[
 k^\perp\cdot i=p^\perp\cdot j=-p^\perp\cdot i=k^\perp\cdot j,
 \qquad |k|<|j|<|i|<|p|,
\]
we obtain
\begin{equation}\label{eq:frequency-coefficient}
 -\Gamma_{i,-j}(e_q)
 =\frac{k^\perp\cdot j}{2\sqrt{2}\pi |q|\,|i|\,|j|}
  \Bigl(r_n\bigl||j|^2-|q|^2\bigr|
        +r_n^{-1}\bigl||i|^2-|q|^2\bigr|\Bigr).
\end{equation}
By linearity and continuity, this gives~\eqref{eq:fourier-curl} on $H$
with $A_n=-\Gamma_{i,-j}(e_k)$ and $B_n=-\Gamma_{i,-j}(e_p)$.

Since $k\cdot\ell>0$ and $p=3k+2n\ell$, we have
\[
 n^2|\ell|^2\le |j|^2-|k|^2<|i|^2-|k|^2<|p|^2\le Cn^2.
\]
The two terms in~\eqref{eq:frequency-coefficient} have the same sign
since $r_n>0$. Thus, using $|k^\perp\cdot j|=n|k^\perp\cdot\ell|$, we obtain
\[
 |A_n|\ge cn(r_n+r_n^{-1}),\qquad |B_n|\le C(r_n+r_n^{-1}).
\]
Now~\eqref{eq:frequency-estimates} follows from $r_n+r_n^{-1}\ge2$.
\end{proof}

\needspace{5\baselineskip}
\begin{proof}[Proof of Theorem~\ref{thm:main}(ii)]
By Proposition~\ref{prop:unforced-singularity}, it suffices to consider the case
\[
 \varnothing\ne\Jset(\Zset)\subseteq\Zset.
\]
Note that in this case $\Zset$ is necessarily infinite by Lemma~\ref{lem:frequency-chain}.
Fix $T>0$ and suppose that $\PathP_T^\mu\wedge\PathQ_T^\mu\ne0$.
Let $M,\rho,v$ be given by Lemma~\ref{lem:entropy-ibp} with
$P=\PathP_T^\mu$. For the modes in Lemma~\ref{lem:frequency-chain},
set $\phi(u)\coloneqq\tanh u_k$. Then $\norm{\phi}_\infty\le1$, and since $\phi$
depends only on the Fourier coordinate $u_k$, we have $D_{i_n}\phi=D_{-j_n}\phi=0$.

Since the indices $i_n,-j_n$ are pairwise distinct, \eqref{eq:entropy-error} gives
\begin{equation}\label{eq:vanishing-error}
 \norm{v_{i_n}}_{L^2(\rho)}+\norm{v_{-j_n}}_{L^2(\rho)}\longrightarrow0.
\end{equation}
Combining~\eqref{eq:vanishing-error} with~\eqref{eq:drift-L2-bound}
and~\eqref{eq:frequency-estimates}, we obtain, for all sufficiently large $n$,
\[
 \norm{\beta_{i_n}}_{L^2(\rho)}+\norm{\beta_{-j_n}}_{L^2(\rho)}\le Cn.
\]
By~\eqref{eq:curl-bound} and $|A_n|\ge cn$ from~\eqref{eq:frequency-estimates},
\begin{equation}\label{eq:normalized-curl-zero}
 \frac1{|A_n|}\left|\int\phi\Gamma_{i_n,-j_n}\,\dd \rho\right|
 \le C\bigl(\norm{v_{i_n}}_{L^2(\rho)}+\norm{v_{-j_n}}_{L^2(\rho)}\bigr)
 \longrightarrow0.
\end{equation}

On the support of $\rho$, $|u_{p_n}|\le M$ by Cauchy--Schwarz.
By~\eqref{eq:frequency-estimates},
\[
 \left|\frac{B_n}{A_n}\int\phi\,u_{p_n}\,\dd \rho\right|
       \le\frac{CM}{n}.
\]
Multiplying~\eqref{eq:fourier-curl} by $\phi/A_n$ and integrating gives
\[
 \left|\int u_k\tanh u_k\,\dd\rho\right|
 \le \frac{1}{|A_n|}
        \left|\int\phi\Gamma_{i_n,-j_n}\,\dd\rho\right|
      +\frac{CM}{n}.
\]
Letting $n$ tend to infinity and using~\eqref{eq:normalized-curl-zero}
gives
\[
 \int u_k\tanh u_k\,\dd\rho=0.
\]
Since $u_k\tanh u_k>0$ for $u_k\ne0$,
$\rho$ is concentrated on $\{u_k=0\}$, where
\[
 \phi=0,\qquad D_k\phi=\sigma_k(1-\phi^2)=\sigma_k.
\]
Taking $f=\phi$ in~\eqref{eq:entropy-ibp} gives
\[
 0<\sigma_k=\int D_k\phi\,\dd \rho
       =-2\int\phi(\beta_k+v_k)\,\dd \rho=0.
\]
This contradiction completes the proof.
\end{proof}

\subsection{Reversible invariant measures}\label{sec:reversible}

\begin{corollary}\label{cor:reversible}
There exists a reversible invariant probability measure if and only if
$\Jset(\Zset)=\varnothing$. In that case, the only such measure is
$\gamma$.

Moreover, for every ergodic invariant probability measure $\mu$,
either $\mu$ is reversible or
\[
 \PathP_T^\mu\perp\PathQ_T^\mu
 \qquad\text{for every }T>0.
\]
\end{corollary}
\begin{proof}
Suppose that $\Jset(\Zset)=\varnothing$. Taking $\mu=\gamma$
in~\eqref{eq:main-endpoints}, we obtain
\[
 \PathP_T^{\gamma}\wedge\PathQ_T^{\gamma}=\OU_T.
\]
Since the common part has mass one,
\[
 \PathP_T^{\gamma}=\PathQ_T^{\gamma}
 =\OU_T,\qquad T>0.
\]
Thus $\gamma$ is invariant and reversible.

Conversely, let $\mu$ be an invariant probability measure and suppose
that $\PathP_T^\mu$ and $\PathQ_T^\mu$ are not mutually singular
for some $T>0$. By Theorem~\ref{thm:main},
$\Jset(\Zset)=\varnothing$ and $\mu(S)>0$.
If $\mu$ is reversible, then~\eqref{eq:main-common} gives $\mu(S)=1$.
If $\mu$ is ergodic, the same conclusion follows from the invariance
of both $\mu|_S=\mu(S)\gamma$ and
$\mu|_{S^c}=\mu-\mu|_S$.
In either case, $\mu=\gamma$.
\end{proof}

\section{Examples and a remark on time reversal}\label{sec:examples}

In this section we introduce three examples. The first illustrates the mutual
singularity of the forward and reversed path laws under two choices of forcing.
The second shows that when the noise acts only on the lowest Fourier modes,
the invariant measure is unique and reversible. The third shows that forcing
on a higher Fourier shell can give rise to both reversible and irreversible
stationary solutions of the same equation.
We conclude with a remark on time reversal with a change of sign.

\begin{example}\label{ex:mutual-singularity}
Consider the interaction of $(1,0)$ and $(0,2)$ under two choices of forcing.
\[
 \begin{alignedat}{2}
  \Zset^{(1)}&=\{\pm(1,0),\pm(0,2)\}, &\qquad &(1,2)\in\Jset(\Zset^{(1)})\setminus\Zset^{(1)},\\[4pt]
  \Zset^{(2)}&=\Z^2\setminus\{0\},   &       &\varnothing\ne\Jset(\Zset^{(2)})\subseteq\Zset^{(2)}.
 \end{alignedat}
\]
In both cases, Theorem~\ref{thm:main}(ii) gives
\[
 \PathP_T^\mu\perp\PathQ_T^\mu
 \qquad\text{for every initial distribution $\mu$ and every $T>0$.}
\]
In the first case, the interaction generates an unforced mode, whereas
in the second case every Fourier mode is forced. These two cases correspond
to Sections~\ref{sec:unforced-proof} and~\ref{sec:closed-proof}, respectively.
\end{example}

\medskip
\begin{example}\label{ex:lowest-shell}
Let $\Zset\subseteq\{(\pm1,0),(0,\pm1)\}$ be nonempty and symmetric.
Every invariant probability measure $\mu$ on $H$ then satisfies $\mu(S)=1$.

\smallskip
Since $|k|=1$ for every $k\in\Zset$, the stationary energy and enstrophy
balances~\cite[Theorem~2.5.5, (2.158), and Exercise~2.5.7, (2.161)]{KS}
give $\mu(H^2\cap H)=1$ and
\[
 \int_H\norm{\Delta u}_{L^2}^2\,\mu(\dd u)
 =\int_H\norm{\nabla u}_{L^2}^2\,\mu(\dd u)=\frac{E_0}{2}.
\]
Subtracting and applying Parseval's identity, we obtain
\[
 \begin{aligned}
  0&=\int_H\bigl(\norm{\Delta u}_{L^2}^2-\norm{\nabla u}_{L^2}^2\bigr)\,\mu(\dd u)\\
   &=\sum_{|j|>1}|j|^2(|j|^2-1)\int_H|u_j|^2\,\mu(\dd u).
 \end{aligned}
\]
Thus $\mu(E_1)=1$ for $E_1=\spanop\{e_j:|j|=1\}$. By continuity, the stationary
solution $u$ with initial distribution $\mu$ stays in $E_1$ $\Prob$-a.s.
Since $B(u,u)=0$ on $E_1$ by Lemma~\ref{lem:geometry},
\[
 u_j(t)=e^{-t}u_j(0),
 \qquad |j|=1,\quad j\notin\Zset.
\]
Stationarity forces these coordinates to vanish, so $\mu(S)=1$.
Since $\Jset(\Zset)=\varnothing$, \eqref{eq:main-common} gives
\[
 \mu=\gamma,\qquad
 \PathP_T^\mu=\PathQ_T^\mu=\OU_T,\qquad T>0.
\]
See~\cite[Example~2.6]{HM} for the four-mode dynamics on $S$
and~\cite[Remark~3.4]{HS2026} for a related energy--enstrophy argument.
Liu, Liu and Shi~\cite[Theorem~A(i)]{LLS2026} also proved uniqueness of
the invariant measure in the vorticity formulation for every positive
viscosity.
\end{example}

\medskip
\begin{example}\label{ex:coexistence}
Let $\Zset\subseteq\{k\in\Z^2:|k|=R\}$ be nonempty and symmetric, with $R>1$.
For fixed forcing on $\Zset$ and sufficiently small viscosity $\nu>0$,
Liu, Liu and Shi~\cite[Theorem~A(ii)]{LLS2026} obtained an ergodic invariant
measure for the vorticity equation assigning zero mass to $\spanop\{f_j:|j|=R\}$.
For their vorticity variable $w$, the velocity $u(t)=-\nu^{-1}\BiotSavart w(t/\nu)$
solves~\eqref{eq:projected} with velocity noise amplitudes scaled by $\nu^{-3/2}$.
Since $\BiotSavart f_j=h_j$, the resulting invariant measure $\eta$ satisfies
$\eta(S)=0$.

For this fixed equation, $\mu_\theta=\theta\gamma+(1-\theta)\eta$ is invariant
with $\mu_\theta(S)=\theta$ for every $\theta\in[0,1]$. Thus~\eqref{eq:main-common} gives
\[
 \PathP_T^{\mu_\theta}\wedge\PathQ_T^{\mu_\theta}
 =\theta\OU_T,\qquad T>0.
\]
\end{example}

\medskip
\begin{remark}[Time reversal with a change of sign]\label{rem:signed}
Let $(\Theta u)(t)=-u(T-t)$. For every $T>0$,
\[
 \PathP_T^\mu\wedge(\PathP_T^\mu\circ\Theta^{-1})
 =
 \begin{cases}
  \mu(S)\OU_T, & \Jset(\Zset)=\varnothing\ \text{and }\mu\text{ is invariant},\\[3pt]
  0, & \Jset(\Zset)\not\subseteq\Zset\ \text{and }\mu\text{ is arbitrary}.
 \end{cases}
\]
By~\eqref{eq:full-measure}, the common part is concentrated on
$A_+\cap\Theta^{-1}(A_+)$. For each unforced mode $e_j$,
applying~\eqref{eq:Apm} to $u$ and $\Theta u$ on this set gives
\[
 g_j(u(T-t))=u_j'(T-t)=\frac{\dd}{\dd t}[-u_j(T-t)]=g_j(-u(T-t)).
\]
Hence $0=g_j(u(t))-g_j(-u(t))=-2|j|^2u_j(t)$ by~\eqref{eq:g}, so $u_j(t)=0$.
Thus the paths lie in $C([0,T];S)$. In the first case,
$\mu|_S=\mu(S)\gamma$ by~\eqref{eq:main-common}, so Lemma~\ref{lem:ou-restriction}
implies that $\PathP_T^\mu$ restricts to $\mu(S)\OU_T$ on this space.
This measure is invariant under both time reversal and change of sign.
Since $\Theta$ preserves $C([0,T];S)$, both path laws restrict to
$\mu(S)\OU_T$ on this space. Hence their common part is $\mu(S)\OU_T$.
In the second case, \eqref{eq:zero-event} applied as in
Proposition~\ref{prop:unforced-singularity} gives $\PathP_T^\mu(C([0,T];S))=0$.

\smallskip
Our argument leaves the case $\varnothing\ne\Jset(\Zset)\subseteq\Zset$
open for this reversal.
\end{remark}

\section*{Funding}
S. Liang is partially supported by the National Natural Science Foundation of China
(NSFC) 12601265.
The author is also partially funded by the Basic Research Program of Jiangsu
(the Natural Science Foundation of Jiangsu Province),
No.~BK20251436, and by the Stability Support Program for Basic Research
(Grant No.~WZJC202601005).

\section*{Declaration of competing interest}
The author declares no competing interests.

\section*{Declaration of generative AI and AI-assisted technologies in the manuscript preparation process}

The author developed the mathematical arguments in this paper.
The author used ChatGPT (OpenAI) and Kimi (Moonshot AI) to help identify potential errors, check
references, and improve the wording and organization of the manuscript.
After using these tools, the author reviewed the suggested changes, independently verified all
mathematical arguments and references, and takes full responsibility for
the content of the paper.

\end{document}